\documentclass[12pt,a4paper]{article}

\usepackage[utf8]{inputenc}
\usepackage{amsmath,amssymb,amsthm,amsfonts}

\usepackage{geometry}
\usepackage{graphicx}
\usepackage{cite}

\usepackage{hyperref}
\hypersetup{
  colorlinks=true,
  linkcolor=blue,
  citecolor=blue,
  urlcolor=blue
}

\theoremstyle{plain}
\newtheorem{theorem}{Theorem}[section]
\newtheorem{lemma}[theorem]{Lemma}
\newtheorem{proposition}[theorem]{Proposition}
\newtheorem{corollary}[theorem]{Corollary}
\theoremstyle{definition}

\theoremstyle{remark}

\title{\textbf{Kirchhoff Indices for Circulant Foliations}}
\author{
    A. D. Mednykh\thanks{School of Mathematical Sciences Hebei Normal University, Shijiazhuang, 050025, China; 
    Sobolev Institute of Mathematics, Novosibirsk, 630090, Russia. \texttt{smedn@mail.ru}} \and 
    I. A. Mednykh\thanks{Sobolev Institute of Mathematics, Novosibirsk, 630090; Novosibirsk State University, Novosibirsk, 630090, Russia. \texttt{ilyamednykh@mail.ru}} \and 
    Shunya Tamura\thanks{Okegawa City Okegawa West Junior High School, 3680-1 Kawataya, Okegawa, 363-0027, Saitama, Japan. \texttt{shunya.tamura059@gmail.com}}}

\date{ }

\begin{document}

\maketitle
\begin{abstract}
We study the Kirchhoff index of connected circulant foliations over a graph $H$ on $m$ vertices.
Each fiber is a circulant graph on $n$ vertices with prescribed jumps, and empty fibers are allowed.

Assuming that an associated rational function has only simple finite zeros, we obtain an exact formula for the Kirchhoff index in terms of Chebyshev polynomials evaluated at these zeros.
The number of terms is independent of $n$ when the base graph and all jumps are fixed.

For a fixed base graph and fixed jumps with greatest common divisor one, we show under the same simplicity assumption that the Kirchhoff index is a cubic polynomial in $n$ plus an exponentially decaying remainder. All three polynomial coefficients are given explicitly.

The results are illustrated by circulant graphs, I-graphs, and generalized Y- and H-graphs.
\end{abstract}


\section{Introduction}
\label{sec:introduction}

Let $G$ be a finite connected graph with $n\geq2$ vertices. Let $D(G)$ denote the diagonal matrix of vertex degrees of $G$, and let $A(G)$ denote the adjacency matrix of $G$. The matrix $L(G)=D(G)-A(G)$ is called the Laplacian matrix of the graph $G$. It is known \cite{Mohar1991} that if the graph is connected, then all eigenvalues of $L(G)$, except for one equal to $0$, are strictly positive. That is, the spectrum of the Laplacian matrix of $G$ is of the form $0=\lambda_1<\lambda_2\leq\dots\leq\lambda_n$. 

The Kirchhoff index of a graph $G$ is based on the notion of resistance distance introduced by Klein and Randi\'c \cite{KleinRandic1993}. More precisely, let the vertices of $G$ be labeled $1,2,\dots,n$. Then the resistance distance between vertices $i$ and $j$, denoted by $r_{ij}=r_{ij}(G)$, is defined as the effective resistance between them when each edge of $G$ is assigned unit resistance. Following \cite{KleinRandic1993}, we define the Kirchhoff index of $G$ as the quantity
\[
\operatorname{Kf}(G)=\frac12\sum_{i=1}^{n}\sum_{j=1}^{n}r_{ij},
\]
where $r_{ii}=0$. This definition was motivated by the well-known Wiener index $W(G)$, which represents the sum of distances over all unordered pairs of vertices in the graph $G$ \cite{Wiener1947}. Klein and Randi\'c \cite{KleinRandic1993} showed that $\operatorname{Kf}(G)\leq W(G)$, with equality holding if and only if the graph $G$ is a tree. The Kirchhoff index can also be expressed in terms of the spectrum of the Laplacian matrix as follows \cite{GutmanMohar1996,ZhuKleinLukovits1996}:
\[
\operatorname{Kf}(G)=n\sum_{j=2}^{n}\frac{1}{\lambda_j}.
\]

Kirchhoff indices for various families of graphs have been studied in \cite{Lukovits1999,Palacios2001,XiaoGutman2003,
ZhangYang2007,Ye2011,Cinkir2016Ladder, Somodi2017,Mitsuhashi2018,BaigonakovaMednykh2019}.
For a physical interpretation of resistance distance and methods for its computation, see \cite{KaganMata2019}.
For recent results on the asymptotic behavior of the Kirchhoff index of lattice graphs, including corrections to some earlier results, see \cite{EcevitBoysal2025}. In particular, the works \cite{Somodi2017} and \cite{Mitsuhashi2018} investigated connections between resistance distance-based indices and graph zeta functions.

Baigonakova and Mednykh \cite{BaigonakovaMednykh2019} derived exact formulas for the Kirchhoff indices of M\"obius ladders and prism graphs, together with cubic asymptotic formulas with exponentially small remainders;
see, in particular, Theorems~3 and~4 and Table~2 of that paper. 
This approach was extended to the circulant graphs $C_n(s_1,\dots,s_k)$ and $C_{2n}(s_1,\dots,s_k,n)$ in  \cite{MednykhMednykh2020Dokl} and developed further, including the prism-like graphs $K_2\mathbin{\square}C_n(s_1,\dots,s_k)$, in \cite{MednykhMednykh2024Sib}. Here $\square$ denotes the Cartesian product.

Accurate evaluation of the Kirchhoff index is useful when comparing graphs with the same number of vertices.
Such comparisons arise in mathematical chemistry and electrical network analysis \cite{KleinRandic1993,KaganMata2019}.
A leading-order estimate alone can conceal differences in lower-order terms. Retaining the quadratic and linear terms and controlling the remainder therefore provides more precise comparisons.


Related methods were developed for counting spanning trees in circulant graphs and circulant foliations in \cite{MednykhMednykh2019,KwonMednykhMednykh2021}. Further results on the structure of their Laplacian characteristic polynomials were obtained in \cite{KwonMednykhMednykh2024,KwonMednykhMednykh2025}. For a survey of related results on cyclic coverings of graphs, see \cite{MednykhMednykh2023}.

In the present paper, we describe the structure of the Kirchhoff index for the infinite family of graphs $H_n=H_n(G_1,G_2,\dots,G_m)$ obtained as a circulant foliation over a connected graph $H$ on $m$ vertices with fibers $G_1,G_2,\dots,G_m$. Each fiber $G_i$ is a circulant graph on $n$ vertices with jumps $s_{i,1},s_{i,2},\dots,s_{i,k_i}$; empty fibers are also allowed. This construction includes generalized Petersen graphs, I-graphs, sandwiches of circulant graphs, and other families of graphs.

Using the Laplacian characteristic polynomial and the residue theorem, we obtain an exact formula for the Kirchhoff index in terms of Chebyshev polynomials evaluated at the zeros of an associated rational function, provided that its finite zeros are simple.
The number of terms in the formula is independent of $n$ when the base graph and all jumps are fixed.

For a fixed base graph and fixed jumps with greatest common divisor one, we further show that, under the same simplicity assumption,
\[
\operatorname{Kf}(H_n)
=c_3n^3+c_2n^2+c_1n
+O\left(\frac{n^2}{A^n}\right),
\qquad A>1.
\]
The coefficients $c_3,c_2,c_1$ are given explicitly in terms of the base graph and the associated rational function. Thus the approximation retains all three polynomial terms and has an error that tends to zero exponentially as $n\to\infty$.

The structure of the paper is as follows. Some preliminary results and basic definitions are given in Section~\ref{sec:preliminaries}. In Section~\ref{sec:circulant_foliation}, we define the notion of circulant foliation over a graph. In Section~\ref{sec:spectral_invariants}, we recall recent results on the Laplacian characteristic polynomial of circulant foliations. In Section~\ref{sec:kirchhoff_index}, the structure of the Laplacian characteristic polynomial and the residue theorem are used to derive explicit formulas for the Kirchhoff index of a circulant foliation over a graph. In Section~\ref{sec:asymptotics}, we derive the three polynomial terms of the asymptotic expansion of the Kirchhoff index of $H_n$ and estimate the exponentially decaying remainder. Finally, in Section~\ref{sec:examples}, we illustrate the obtained results by a series of examples.

\section{Basic definitions and preliminary facts}
\label{sec:preliminaries}

We use the notation and basic definitions from
\cite{KwonMednykhMednykh2021}.
Consider a finite connected graph $G$, allowed to have
multiple edges but without loops.
We denote the vertex and edge sets of $G$ by $V(G)$
and $E(G)$, respectively. Given $u,v\in V(G)$, we set $a_{uv}$ to be the number of edges between vertices $u$ and $v$.
The matrix $A=A(G)=(a_{uv})_{u,v\in V(G)}$ is called the adjacency matrix of the graph $G$. The degree $d_v$ of a vertex $v\in V(G)$ is defined by $d_v=\sum_{u\in V(G)}a_{uv}$. Let $D=D(G)$ be the diagonal matrix indexed by the elements of $V(G)$ with diagonal entries $d_v$. The matrix $L=L(G)=D(G)-A(G)$ is called the Laplacian matrix of the graph $G$. The characteristic polynomial of the Laplacian matrix of $G$ is defined as the polynomial $\chi_G(\lambda)=\det(L(G)-\lambda I)$, where $I$ is the identity matrix of order equal to the number of vertices of $G$.

In this paper, we prefer to deal with a more general definition of the Laplacian. Let $X=(x_v)_{v\in V(G)}$ be a family of variables and let $X(G)$ be the diagonal matrix indexed by the elements of $V(G)$ with diagonal entries $x_v$. The generalized Laplacian matrix of $G$, denoted by $L(G,X)$, is given by $L(G,X)=X(G)-A(G)$. In the particular case $x_v=d_v$ for all $v\in V(G)$, we have $L(G,X)=L(G)$.

We call an $n\times n$ matrix circulant, and denote it by $\text{circ}(a_0,a_1,\dots,a_{n-1})$, if it is of the form
\[
\text{circ}(a_0,a_1,\dots,a_{n-1})=
\begin{pmatrix}
a_0 & a_1 & a_2 & \dots & a_{n-1}\\
a_{n-1} & a_0 & a_1 & \dots & a_{n-2}\\
\vdots & \vdots & \vdots & \ddots & \vdots\\
a_1 & a_2 & a_3 & \dots & a_0
\end{pmatrix}.
\]

Recall \cite{Davis1994} that the eigenvalues of the matrix $C=\text{circ}(a_0,a_1,\dots,a_{n-1})$ are given by the following simple formulas: $\lambda_j=p(\varepsilon_n^j)$, $j=0,1,\dots,n-1$, where $p(x)=a_0+a_1x+\dots+a_{n-1}x^{n-1}$ and $\varepsilon_n$ is a primitive $n$-th root of unity.
Moreover, the circulant matrix satisfies $C=p(J_n)$, where $J_n=\text{circ}(0,1,0,\dots,0)$ is the matrix representation of the shift operator. We note that all $n\times n$ circulant matrices share a common basis of eigenvectors.
Hence, we can simultaneously diagonalize any set of $n\times n$ circulant matrices.

Let $s_1,s_2,\dots,s_k$ be integers such that $1\leq s_1<s_2<\dots<s_k<\frac{n}{2}$.
The circulant graph $C_n(s_1,s_2,\dots,s_k)$ has $n$ vertices $0,1,2,\dots,n-1$,
where each vertex $i$, $0\leq i\leq n-1$, is adjacent precisely to the vertices $i\pm s_1,i\pm s_2,\dots,i\pm s_k\pmod n$.
All vertices of the graph are of even degree $2k$. In this paper, we also allow the empty circulant graph $C_n(\emptyset)$ consisting of $n$ isolated vertices.

\section{Circulant foliation over a graph}
\label{sec:circulant_foliation}

Following \cite{KwonMednykhMednykh2021}, let $H$ be a finite connected graph with vertices $v_1,v_2,\dots,v_m$, allowed to have multiple edges but without loops. Denote by $a_{ij}$ the number of edges between vertices $v_i$ and $v_j$. Since $H$ has no loops, we have $a_{ii}=0$. To define the circulant foliation $H_n=H_n(G_1,G_2,\dots,G_m)$, we assign a circulant graph $G_i=C_n(s_{i,1},s_{i,2}, \dots,s_{i,k_i})$ to each vertex $v_i$. In the case $G_i=C_n(\emptyset)$, we set $k_i=0$ and $s_{i,0}=0.$   In what follows, we adopt the convention that an empty sum is zero.

The circulant foliation $H_n=H_n(G_1,G_2,\dots,G_m)$ over $H$ with fibers $G_1,G_2,\dots,G_m$ is a graph with the vertex set
\[
V(H_n)=\{(k,v_i)\mid k=0,1,\dots,n-1,\ i=1,2,\dots,m\},
\]
where for a fixed $k$ the vertices $(k,v_i)$ and $(k,v_j)$ are connected by $a_{ij}$ edges, while for a fixed $i$, the vertices $(k,v_i)$,
$k=0,1,\dots,n-1$, induce the fiber $G_i$. Within this fiber, the vertex $(k,v_i)$ is adjacent precisely to the vertices
\[
(k\pm s_{i,j},v_i),\qquad 1\leq j\leq k_i,
\]
with the first coordinate taken modulo $n$.
If $k_i=0$, there are no edges within this fiber. Throughout the paper, we refer to $H$ as the base graph of the circulant foliation $H_n$.

There is a projection $\phi:H_n\to H$ sending the vertices $(k,v_i)$, $k=0,1,\dots,n-1$, and edges between them to the vertex $v_i$. For a given $k$, the edges between the vertices $(k,v_i)$ and $(k,v_j)$, $i\neq j$, correspond bijectively to the edges between $v_i$ and $v_j$. For each vertex $v_i$ of the graph $H$, the subgraph induced by $\phi^{-1}(v_i)$ is isomorphic to $G_i$, $i=1,2,\dots,m$.

Suppose that at least one fiber contains an edge. As shown in \cite{KwonMednykhMednykh2021}, the graph $H_n$ is connected if and only if
\[
\gcd(n,s_{i,j}:\, 1\leq i\leq m,\ 1\leq j\leq k_i)=1.
\]
In what follows, we assume that this condition holds. When studying the asymptotic behavior as $n\to\infty$, we assume that all jumps are fixed and
\[
\gcd(s_{i,j}:\, 1\leq i\leq m,\ 1\leq j\leq k_i)=1.
\]

As the first example, we consider the sandwich graph $SW_n=H_n(G_1,G_2,\dots,G_m)$. The graph $SW_n$ has the path graph on $m$ vertices $v_1,v_2,\dots,v_m$ as its base graph $H$, with prescribed circulant graphs $G_i$. A particular case of this construction, known as the I-graph $I(n;k,l)$, occurs by taking $m=2$, $G_1=C_n(k)$, and $G_2=C_n(l)$. Also, the generalized Petersen graph \cite{SteimleStaton2009} arises as $GP(n,k)\cong I(n;k,1)$. For convenience, we also use the notation $I(n;0,l)$ for the case $G_1=C_n(\emptyset)$ and $G_2=C_n(l)$.

\begin{figure}
\begin{center}
\includegraphics[scale=0.3]{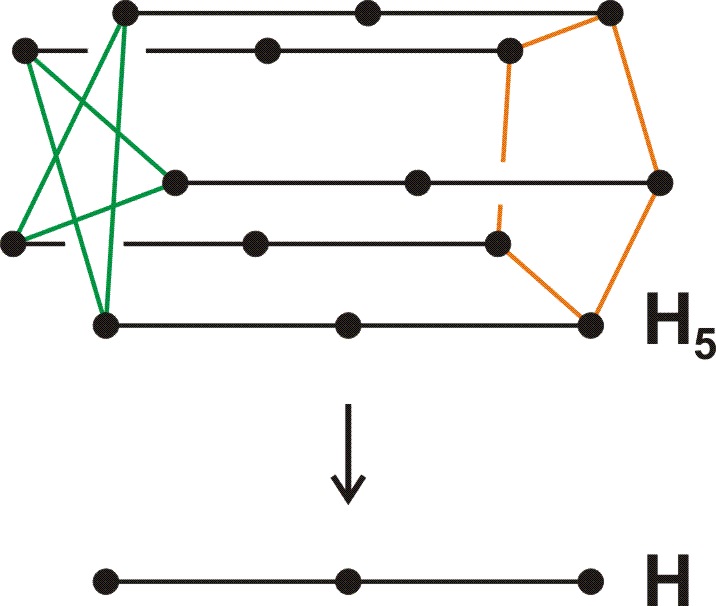}\par
\caption{Circulant foliation $H_5$.}
\end{center}
\end{figure}

As the second example, we consider the generalized Y-graph $Y_n=Y_n(G_1,G_2,G_3)$, where $G_1,G_2,G_3$ are given circulant graphs on $n$ vertices. To construct $Y_n$, we consider a Y-shaped graph $H$ consisting of four vertices $v_1,v_2,v_3,v_4$ and three edges $v_1v_4,v_2v_4,v_3v_4$. Let $G_4=C_n(\emptyset)$ be the empty graph on $n$ vertices. Then, by definition, we put $Y_n=H_n(G_1,G_2,G_3,G_4)$.

The third example is the generalized H-graph $H_n(G_1,\dots,G_6)$, where $G_1,\dots,G_4$ are given circulant graphs and $G_5=G_6=C_n(\emptyset)$ are the empty graphs on $n$ vertices.
In this case, we take $H$ to be the graph with vertices $v_1,\dots,v_6$ and edges
\[
v_1v_5,\quad v_5v_3,\quad v_2v_6,\quad v_6v_4,\quad v_5v_6.
\]
For brevity, we also denote this graph by
$H_n(G_1,G_2,G_3,G_4)$.

Suppose that the adjacency matrix of the graph $H$ is $A(H)=(a_{ij})_{i,j=1}^m$. Then, the adjacency matrix of the circulant foliation $H_n$ over the graph $H$ with fibers $G_i$ is given by a block matrix where the diagonal blocks are
\[
\sum_{p=1}^{k_i}(J_n^{s_{i,p}}+J_n^{-s_{i,p}})
\]
and the off-diagonal blocks are $a_{ij}I_n$, where $I_n$ is the identity matrix of order $n$.

As a result, the Laplacian matrix $L=D(H_n)-A(H_n)$ of $H_n$ is given by the formula
\[
L=
\begin{pmatrix}
\ell_1(J_n) & -a_{1,2}I_n & -a_{1,3}I_n
& \dots & -a_{1,m}I_n\\
-a_{2,1}I_n & \ell_2(J_n) & -a_{2,3}I_n
& \dots & -a_{2,m}I_n\\
\vdots & \vdots & \vdots & \ddots & \vdots\\
-a_{m,1}I_n & -a_{m,2}I_n & -a_{m,3}I_n
& \dots & \ell_m(J_n)
\end{pmatrix},
\]
where $d_i$ is the degree of $v_i$ in the base graph $H$ and
\[
\ell_i(z)=d_i+
\sum_{j=1}^{k_i}
\left(2-z^{s_{i,j}}-z^{-s_{i,j}}\right).
\]
In particular, $\ell_i(z)=d_i$ when $k_i=0$.

\section{Spectral invariants of graph \texorpdfstring{$H_n$}{Hn}}
\label{sec:spectral_invariants}

Let $H$ be a finite connected graph with the set of vertices $V(H)=\{v_1,v_2,\dots,v_m\}$. Consider the circulant foliation $H_n=H_n(G_1,G_2,\dots,G_m)$, with base graph $H$ and fibers $G_i=C_n(s_{i,1},s_{i,2},\dots,s_{i,k_i})$, $i=1,2,\dots,m$.

Consider the following Laurent polynomial:
\[
P(\lambda,z)=\det
\begin{pmatrix}
\ell_1(z)-\lambda & -a_{1,2} & -a_{1,3}
& \dots & -a_{1,m}\\
-a_{2,1} & \ell_2(z)-\lambda & -a_{2,3}
& \dots & -a_{2,m}\\
\vdots & \vdots & \vdots & \ddots & \vdots\\
-a_{m,1} & -a_{m,2} & -a_{m,3}
& \dots & \ell_m(z)-\lambda
\end{pmatrix}.
\]
We need also one more polynomial $Q(\lambda,w)$ defined by the formula
\[
Q(\lambda,w)=\det
\begin{pmatrix}
\omega_1-\lambda & -a_{1,2} & -a_{1,3}
& \dots & -a_{1,m}\\
-a_{2,1} & \omega_2-\lambda & -a_{2,3}
& \dots & -a_{2,m}\\
\vdots & \vdots & \vdots & \ddots & \vdots\\
-a_{m,1} & -a_{m,2} & -a_{m,3}
& \dots & \omega_m-\lambda
\end{pmatrix},
\]
where
\[
\omega_i=2k_i+d_i-2\sum_{j=1}^{k_i}T_{s_{i,j}}(w),
\quad i=1,2,\dots,m,
\]
and $T_s(w)$ is the Chebyshev polynomial of the first kind. The polynomials $P(\lambda,z)$ and $Q(\lambda,w)$ are related as follows:
\[
P(\lambda,z)=Q\left(\lambda,\frac{z+z^{-1}}2\right).
\]
In particular, $P(\lambda,1)=Q(\lambda,1)=\chi_H(\lambda)$.
\bigskip

We need the following theorem, previously proved in \cite{KwonMednykhMednykh2025}. For the reader's convenience, we present a shorter proof than that given in \cite{KwonMednykhMednykh2025}.

\bigskip
\begin{theorem}
\label{thm:char_poly}
Set $s = s_{1,k_1} + s_{2,k_2} + \dots + s_{m,k_m}.$ Let $\eta(\lambda)$ be the leading coefficient of $Q(\lambda,w/2)$ with respect to $w$.  For $\eta(\lambda)\neq0$, let $w_1,\dots,w_s$ be the roots of $Q(\lambda,w)=0$, counted with multiplicity. Then the characteristic polynomial $\chi_n(\lambda)=\det(L(H_n)-\lambda I)$ is given by
\[
\chi_n(\lambda)=(-1)^{ns}\eta(\lambda)^n
\prod_{p=1}^{s}(2T_n(w_p)-2).
\]

At exceptional values of $\lambda$ where $\eta(\lambda)=0$, the formula is interpreted by continuity.
\end{theorem}

\begin{proof}
By simultaneous diagonalization of the circulant blocks of $L(H_n)$, followed by a permutation of the coordinates, we obtain
\[
\chi_n(\lambda)=\prod_{j=0}^{n-1}
P(\lambda,\varepsilon_n^j)=\prod_{j=0}^{n-1}Q(\lambda,\cos(2\pi j/n)),
\]
where $\varepsilon_n=e^{2\pi i/n}$. The degree of $Q(\lambda,w)$ in $w$ is at most $s$. The coefficient of $w^s$ is not identically zero as a polynomial in $\lambda$: its highest-degree term in $\lambda$ arises by choosing the highest power of $w$ in each nonempty fiber and $-\lambda$ in each empty fiber.

For $\eta(\lambda)\neq0$, write
\[
Q(\lambda,w)=2^s\eta(\lambda)\prod_{p=1}^{s}(w-w_p).
\]
Since
\[
T_n(w)-1=2^{n-1}\prod_{j=0}^{n-1}(w-\cos(2\pi j/n)),
\]
substitution into the product for $\chi_n(\lambda)$ gives the desired formula. The remaining values of $\lambda$ follow by continuity.
\end{proof}

\section{Kirchhoff index for circulant foliations}
\label{sec:kirchhoff_index}

For a connected graph $G$ on $N$ vertices, the Kirchhoff index can be expressed in terms of its Laplacian characteristic polynomial $\chi_G(\lambda)$ as follows:
\[
\operatorname{Kf}(G)=-\frac{N\chi_G''(0)}{2\chi_G'(0)}.
\]
Indeed, since
\[
\chi_G(\lambda)=-\lambda\prod_{j=2}^{N}(\lambda_j-\lambda),
\]
we have
\[
-\frac{\chi_G''(0)}{2\chi_G'(0)}
=\sum_{j=2}^{N}\frac1{\lambda_j}
=\frac{\operatorname{Kf}(G)}{N}.
\]
For the one-vertex graph, the sum is empty and its Kirchhoff index is zero.

Let
\[
R(w)=\frac{Q(0,w)}{\partial_\lambda Q(0,w)}.
\]
Here $R$ is regarded as a rational function after cancellation of common factors.
If $R$ has a pole at infinity, we set
$1/R(\infty)=0$.

We first establish some properties of the zeros of $Q(0,w)$ and $R(w)$.
The corresponding properties of $Q(0,w)$ were studied in \cite[Lemmas~4.1 and~6.3]{KwonMednykhMednykh2021}.
\begin{lemma}
\label{lem:unique_simple_zero}
Both functions $Q(0,w)$ and $R(w)$ have a simple zero at $w=1.$ 

\end{lemma}

\begin{proof}
First of all, that  all  roots of $R(w)$ are also the  roots of $Q(0,w).$ 
So, it is sufficient to prove lemma  only  for $Q(0,w).$  Since $Q(\lambda,1)=\chi_H(\lambda)$, we have $Q(0,1)=0$.
Let $\tau(H)$ be the number of spanning trees of $H.$ By the matrix-tree theorem, each diagonal cofactor of $L(H)$ equals $\tau(H)$. Since the graph $H$ is connected, we have $\tau(H)>0.$ 
 
Since $T_s'(1)=s^2$, we have $\omega_i'(1)=-2\sum_{j=1}^{k_i}s_{i,j}^2.$ 
Let us set $q=\sum_{i=1}^{m}\sum_{j=1}^{k_i}s_{i,j}^2.$
Differentiating the determinant defining $Q(\lambda,w)$ gives
\[
\partial_w Q(0,1)
=\tau(H)\sum_{i=1}^{m}\omega_i'(1)
=-2q\tau(H)
\]
and
\[
\partial_\lambda Q(0,1)=-m\tau(H).
\]

Since at least one fiber contains an edge, we have $q>0$. Thus both derivatives are nonzero.
Since $Q(0,1)=0$ we have
$$R^{'}(1)=\frac{\partial_{w}Q(0,1)}{\partial_{\lambda}Q(0,1)}\neq0.$$
\end{proof}

\bigskip

The main result of the paper is the following theorem.
\begin{theorem}
\label{thm:kirchhoff_exact}
Suppose that the circulant foliation $H_n$ is connected.
Assume that all finite zeros of $R(w)$ are simple.
Then the Kirchhoff index of $H_n$ is given by
\[
\begin{aligned}
\frac{\operatorname{Kf}(H_n)}{m\,n}
=\frac{\operatorname{Kf}(H)}{m}
-\frac{n}{R(\infty)}+\frac{1}{2R'(1)}
\left(\frac{n^2-1}{3}-\frac{R''(1)}{R'(1)}\right)+\sum_{\substack{\alpha\neq1\\R(\alpha)=0}}
\frac{nU_{n-1}(\alpha)}{R'(\alpha)(T_n(\alpha)-1)}.
\end{aligned}
\]
Here $T_n$  and $U_{n-1}$ are the Chebyshev polynomials of the first and second kind respectively.
\end{theorem}

To prove  the theorem, we begin with the following proposition and two preliminary lemmas,
\smallskip

\begin{proposition}
\label{prop:residue_sum}
Let $R(w)$ be a nonzero rational function whose finite zeros are all simple, and let $T(w)$ be a nonconstant polynomial.
Suppose that $R$ and $T$ have exactly one common zero, at $w=1$, which is simple for both functions.
 Then
$$\begin{aligned}
\sum_{\substack{T(\beta)=0\\ \beta\neq1}}
\frac{1}{R(\beta)}
=-\operatorname*{Res}_{w=\infty}
\frac{T'(w)}{R(w)T(w)}-\operatorname*{Res}_{w=1}
\frac{T'(w)}{R(w)T(w)}-\sum_{\substack{R(\alpha)=0\\\alpha\neq1}}
\frac{T'(\alpha)}{R'(\alpha)T(\alpha)}.
\end{aligned}$$
If $R$ has a pole at $\beta$, the corresponding value $1/R(\beta)$ is understood to be zero.
\end{proposition}

\begin{proof} Denote by  $\mathcal B$  the set of distinct zeros of $T$, and let $\nu_\beta$ be the multiplicity of $\beta\in\mathcal B$.
Consider the rational function
\[
f(w)=\frac{T'(w)}{R(w)T(w)}.
\]
At a zero $\beta\neq1$ of $T$, the residue is
\[
\operatorname*{Res}_{w=\beta}f(w)
=\frac{\nu_\beta}{R(\beta)}.
\]
This residue is zero if $R$ has a pole at $\beta$. At a zero $\alpha\neq1$ of $R$, we have
\[
\operatorname*{Res}_{w=\alpha}f(w)
=\frac{T'(\alpha)}{R'(\alpha)T(\alpha)}.
\]
The point $w=1$ is a pole of order two. There are no other finite poles. The sum of the residues of a rational function on the Riemann sphere is zero. Thus
\[
\begin{aligned}
0=\operatorname*{Res}_{w=\infty}f(w)
+\operatorname*{Res}_{w=1}f(w)
+\sum_{\substack{\beta\in\mathcal B\\\beta\neq1}}
\frac{\nu_\beta}{R(\beta)}
+\sum_{\substack{R(\alpha)=0\\\alpha\neq1}}
\frac{T'(\alpha)}{R'(\alpha)T(\alpha)}.
\end{aligned}
\]

Rearranging gives the stated identity.
\end{proof}

\begin{lemma}
\label{lemresinf}
Let $R(w)$ be a rational function and $T(w)$ a polynomial of degree $n$.
If $R(\infty)\neq0$, then
\[
\operatorname*{Res}_{w=\infty}
\frac{T'(w)}{R(w)T(w)}
=-\frac{n}{R(\infty)},
\]
where $1/R(\infty)=0$ if $R$ has a pole at infinity.
\end{lemma}

\begin{proof}
As $w\to\infty$, we have
\[
\frac1{R(w)}=\frac1{R(\infty)}+O(w^{-1})
\]
and
\[
\frac{T'(w)}{T(w)}=\frac{n}{w}+O(w^{-2}).
\]
Consequently,
\[
\frac{T'(w)}{R(w)T(w)}
=\frac{n}{wR(\infty)}+O(w^{-2}).
\]
The residue at infinity is the negative of the coefficient of $w^{-1}$, which gives the result.
\end{proof}

\begin{lemma}
\label{lem:residue_one}
Let $R(w)$ and $T(w)$ be a rational function and a polynomial, respectively.
Suppose that both have a simple zero at $w=1$.
Then
\[
\operatorname*{Res}_{w=1}
\frac{T'(w)}{R(w)T(w)}
=\frac1{2R'(1)}
\left(\frac{T''(1)}{T'(1)}
-\frac{R''(1)}{R'(1)}\right).
\]
\end{lemma}

\begin{proof}
The rational function $f(w)=T'(w)/(R(w)T(w))$ has a pole of order two at $w=1$.
So the required residue can be calculated by making use of the formula
\[
\operatorname*{Res}_{w=1}f(w)
=\lim_{w\to1}\frac{d}{dw}\bigl(f(w)(w-1)^2\bigr).
\]
Taking into account that $R(1)=T(1)=0$
and $R'(1)T'(1)\neq0$, Taylor expansion gives
\[
\begin{aligned}
f(w)(w-1)^2
=\frac1{R'(1)}+\frac1{2R'(1)}
\left(\frac{T''(1)}{T'(1)}
-\frac{R''(1)}{R'(1)}\right)(w-1)+O((w-1)^2).
\end{aligned}
\]
Hence
\[
\operatorname*{Res}_{w=1}f(w)
=\frac1{2R'(1)}
\left(\frac{T''(1)}{T'(1)}
-\frac{R''(1)}{R'(1)}\right).
\]
\end{proof}

\begin{proof}[Proof of Theorem~\ref{thm:kirchhoff_exact}]
Recall that the characteristic polynomial of the circulant foliation $H_n$ is $\chi_n(\lambda)=\det(L-\lambda I)$.
To solve the eigenvalue problem for $L-\lambda I$, we can replace $J_n$ by the diagonal matrix $\widetilde J_n=\operatorname{diag} (1,\varepsilon_n,\dots,\varepsilon_n^{n-1})$, where $\varepsilon_n=e^{2\pi i/n}$. After a permutation of the coordinates, the matrix $L-\lambda I$ splits into a direct sum of $n$ matrices of size $m\times m$:
\[
M_j(\lambda)=
\begin{pmatrix}
\ell_1(\varepsilon_n^j)-\lambda & -a_{1,2}
& \dots & -a_{1,m}\\
-a_{2,1} & \ell_2(\varepsilon_n^j)-\lambda
& \dots & -a_{2,m}\\
\vdots & \vdots & \ddots & \vdots\\
-a_{m,1} & -a_{m,2} & \dots
& \ell_m(\varepsilon_n^j)-\lambda
\end{pmatrix},
\]
where $j=0,1,\dots,n-1$.
Denote the eigenvalues of $M_j(0)$ by $\lambda_{1,j},\dots,\lambda_{m,j}$.
They are the roots of $P(\lambda,\varepsilon_n^j)=0$ and together form the full set of eigenvalues of $L$, counted with multiplicity.

For $j=0$, we have $P(\lambda,1)=\det(L(H)-\lambda I)=\chi_H(\lambda)$.
Since the base graph is connected, $\chi_H(\lambda)$ has a simple zero at $\lambda=0$. We may suppose that $\lambda_{1,0}=0$. Since $P(\lambda,1)=Q(\lambda,1)$, we get
\[
\frac{\operatorname{Kf}(H)}m
=\sum_{i=2}^{m}\frac1{\lambda_{i,0}}
=-\frac{\partial_\lambda^2 Q(0,1)}
{2\partial_\lambda Q(0,1)}.
\]

Since $\lambda_{1,0}=0$ is the unique zero eigenvalue
of $L=L(H_n)$, we have
\[
\frac{\operatorname{Kf}(H_n)}{mn}
=\sum_{i=2}^{m}\frac1{\lambda_{i,0}}
+\sum_{j=1}^{n-1}\sum_{i=1}^{m}
\frac1{\lambda_{i,j}}.
\]
For a fixed $j\geq1$, put $w_j=\cos(2\pi j/n)$.
Then
\[
\prod_{i=1}^{m}(\lambda_{i,j}-\lambda)
=P(\lambda,\varepsilon_n^j)=Q(\lambda,w_j).
\]
Taking the logarithmic derivative at $\lambda=0$
gives
\[
\sum_{i=1}^{m}\frac1{\lambda_{i,j}}
=-\frac{\partial_\lambda Q(0,w_j)}{Q(0,w_j)}
=-\frac1{R(w_j)}.
\]
As a partial result, we have
\begin{equation}
\label{eq:kirchhoff_spectral_sum}
\frac{\operatorname{Kf}(H_n)}{mn}
=\frac{\operatorname{Kf}(H)}m
-\sum_{j=1}^{n-1}\frac1{R(\cos(2\pi j/n))}.
\end{equation}
This identity holds for every connected circulant foliation, without any simplicity assumption on the zeros of $R(w)$.

Note that the roots of the polynomial \(T(w) = T_n(w) - 1\), counted with multiplicity, are precisely the values \(\cos(2\pi j/n)\) for \(j = 0, \dots, n-1\).

By Lemma~\ref{lem:unique_simple_zero}, $w=1$ is a simple zero of $R(w)$. It is also a simple zero of $T(w)$ since $T_n'(1)=n^2$.

Since $H_n$ is connected, $Q(0,w_j)\neq0$ for $j=1,\dots,n-1$.
Thus $w=1$ is the only common zero of $R(w)$ and $T(w)$. Moreover, since $\deg_{w}(\partial_{\lambda}Q(0,w))\leq\deg_{w}(Q(0,w))$ we have $R(\infty)\neq0.$ See Remark~2 for details.

By Proposition~\ref{prop:residue_sum}, we get
\[
\begin{aligned}
-\sum_{j=1}^{n-1}\frac1{R(\cos(2\pi j/n))}
=\operatorname*{Res}_{w=\infty}
\frac{T'(w)}{R(w)T(w)}
+\operatorname*{Res}_{w=1}
\frac{T'(w)}{R(w)T(w)}
+\sum_{\substack{\alpha\neq1\\R(\alpha)=0}}
\frac{T'(\alpha)}{R'(\alpha)T(\alpha)}.
\end{aligned}
\]
Taking into account that $T_n'(w)=nU_{n-1}(w)$, $T_n'(1)=n^2$, and $T_n''(1)=n^2(n^2-1)/3$, and applying Lemmas~\ref{lemresinf} and~\ref{lem:residue_one}, we get
\[
\begin{aligned}
-\sum_{j=1}^{n-1}\frac1{R(\cos(2\pi j/n))}
=-\frac{n}{R(\infty)}
+\frac1{2R'(1)}
\left(\frac{n^2-1}{3}-\frac{R''(1)}{R'(1)}\right)
+\sum_{\substack{\alpha\neq1\\R(\alpha)=0}}
\frac{nU_{n-1}(\alpha)}
{R'(\alpha)(T_n(\alpha)-1)}.
\end{aligned}
\]
Substituting the latter into relation (\ref{eq:kirchhoff_spectral_sum}) between $\operatorname{Kf}(H_n)$ and $\operatorname{Kf}(H)$ gives the result.
\end{proof}

\subsection*{\textrm{\bf{Conclusion remarks.}}}

Below, we establish several remarks which help us to calculate the polynomial part of Kirchhoff index formula. 
They are especially effective in the case of small size of a given graph $H.$ 

In accordance with the preceding notation, let \(\tau = \tau(H)\) denote the number of spanning trees, and let \(r_{ij} = r_{ij}(H)\) denote the effective resistances between pairs of vertices in the connected base graph \(H\), where each edge is assigned unit resistance. We adopt the following notation for simple functions of our defining parameters \(s_{i,j}\): 
\[q_i=\sum_{j=1}^{k_i}s_{i,j}^2,\qquad
t_i=\sum_{j=1}^{k_i}s_{i,j}^4,\qquad
q=\sum_{i=1}^m q_i>0,\qquad t=\sum_{i=1}^m t_i.\]

{\bf Remark 1.}  It follows from the proof of lemma \ref{lem:unique_simple_zero} that $$R'(1)=\frac{2q}{m}.$$

{\bf Remark 2.}\label{lem:R_infinity}
Let $\mathcal E=\{i:k_i=0\}$ and let $B=L(H)_{\mathcal E,\mathcal E}$ be the corresponding principal submatrix of $L(H)$. 
Then
\[
\frac{1}{R(\infty)}
=-\operatorname{tr}(B^{-1}),
\]
where the right-hand side is interpreted as zero if $\mathcal E=\emptyset$.
In particular, $R(\infty)\neq0$.

\begin{proof}
Let $r=m-|\mathcal E|$.
From the definition of $\eta(\lambda)$ in Theorem~\ref{thm:char_poly}, we obtain
\[
\eta(\lambda)=(-1)^r\det(B-\lambda I),
\]
where the empty determinant is one.

Indeed, each nonempty fiber contributes $-w^{s_{i,k_i}}$ to the leading term of $Q(\lambda,w/2)$, and the remaining factor is $\det(B-\lambda I)$.

If $\mathcal E\neq\emptyset$, the matrix $B$ is positive definite. Indeed, for any nonzero vector indexed by $\mathcal E$, its extension by zero to the remaining vertices is nonconstant and hence has strictly positive Laplacian quadratic form.

Thus $\eta(0)\neq0$ in either case.
Comparing the leading coefficients in $w$, we obtain
\[
\lim_{w\to\infty}
\frac{\partial_\lambda Q(0,w)}{Q(0,w)}
=\frac{\eta'(0)}{\eta(0)}.
\]
Hence $1/R(w)$ has a finite limit at infinity, so $R(\infty)\neq0$.
By Jacobi's formula,
\[
\frac{1}{R(\infty)}
=\frac{\eta'(0)}{\eta(0)}
=-\operatorname{tr}(B^{-1}),
\]
with the stated convention when $\mathcal E=\emptyset$.
\end{proof}

{\bf Remark 3.}
For $R(w)=Q(0,w)/\partial_\lambda Q(0,w)$, we have 
$$\frac{R''(1)}{R'(1)}=\frac{t-q}{3q}
+4\sum_{1\le i<j\le m} r_{ij}
 \left(\frac{q_i+q_j}{m}-\frac{q_iq_j}{q}\right).
$$

\begin{proof}
Let $B_i$ and $B_{ij}$ be obtained from $L(H)$ by deleting the rows and columns indexed by $i$ and by $\{i,j\}$, respectively. The matrix-tree theorem gives $\det B_i=\tau$. For $i\ne j$, grounding $v_j$ and injecting a unit current at $v_i$ gives
\[
r_{ij}=(B_j^{-1})_{ii}=\frac{\det B_{ij}}{\tau}
\qquad\text{(see also \cite{Bapatetal}).}
\]
Here the remaining indices keep their original labels and the empty determinant is one. In $\det(L(H)+{\rm diag}(x_1,\ldots,x_m))$, the coefficients of $x_i$ and $x_ix_j$ are $\det B_i$ and $\det B_{ij}$. Since $\det L(H)=0$, setting $x_i=\omega_i(w)-d_i-\lambda$ gives
\[
Q(\lambda,w)=\tau\sum_i x_i+\tau\sum_{i<j}r_{ij}x_ix_j
+\text{terms of degree at least three in the } x_i.
\]
At $(\lambda,w)=(0,1)$ every $x_i$ vanishes. 

As in Lemma~5.1, $\partial_w Q(0,1)=-2q\tau$ and $\partial_\lambda Q(0,1)=-m\tau\ne0$ there.
Thus $R$ is regular at $1$, with $R(1)=0$ and $R'(1)=\partial_w Q(0,1)/\partial_\lambda Q(0,1)=2q/m$.
Using $T_s'(1)=s^2$ and $T_s''(1)=s^2(s^2-1)/3$, we find
\[
\omega_i'(1)=-2q_i,\qquad \omega_i''(1)=-\frac23(t_i-q_i).
\]
At the same point, $\partial_w^2(x_ix_j)=2\omega_i'(1)\omega_j'(1)$ and $\partial_w\partial_\lambda(x_ix_j)=-\omega_i'(1)-\omega_j'(1)$.
Hence
\[
\partial_w^2 Q=-\frac{2\tau}{3}(t-q)+8\tau\sum_{i<j}q_iq_jr_{ij}, \qquad
\partial_w\partial_\lambda Q=2\tau\sum_{i<j}(q_i+q_j)r_{ij}.
\]
Differentiate $Q(0,w)=R(w)\partial_\lambda Q(0,w)$ twice. Since $R(1)=0$, we obtain
\[
\partial_w^2 Q=R''(1)\partial_\lambda Q+2R'(1)\partial_w\partial_\lambda Q .
\]
Dividing by $\partial_w Q=R'(1)\partial_\lambda Q$ gives
\[
\frac{R''(1)}{R'(1)}
=\frac{\partial_w^2 Q}{\partial_w Q}-2\frac{\partial_w\partial_\lambda Q}{\partial_\lambda Q},
\]
which yields the result upon substitution.
\end{proof}

\section{Asymptotic behavior of the Kirchhoff index}
\label{sec:asymptotics}

In this section, we obtain an asymptotic formula for the Kirchhoff index. To do this, we must impose certain conditions. In what follows, we assume that the base graph \(H\) and all jumps \(s_{i,j}\) are fixed, and that the condition
$$\gcd (s_{i,j}:1\le i\le m,\ 1\le j\le k_{i})=1$$
is satisfied. The reason for this requirement and ways to relax it are discussed in our recent paper\cite{MednykhMednykh2019}.
 First, we establish the following technical lemma.
\begin{lemma}
\label{lem:no_more_zero}
 Suppose that greatest 
common divisor of all jumps $s_{i,j}:1\leq i\leq m,\ 1\leq j\leq k_i$  is one. Then $w=1$ is the only zero of each function  $Q(0,w)$ and $R(w)$ in $[-1,1]$.

\end{lemma}

\begin{proof}
First of all, that  all  roots of $R(w)=\frac{Q(0,w)}{\partial_{\lambda}Q(0,w)}$ are also the  roots of $Q(0,w).$  Note the converse, in general, is not true.
So, it is sufficient to prove lemma  only  for $Q(0,w).$ 
 For $w\in[-1,1]$, write $w=\cos\theta$, where $0\leq\theta\leq\pi$. Then,  by definition of $Q(0,w),$ we have
\[
\begin{aligned}
\omega_i
=\omega_i(w)
&=d_i+2\sum_{j=1}^{k_i}
(1-\cos(s_{i,j}\theta))\\
&\geq d_i=\sum_{j\ne i}a_{ij}.
\end{aligned}
\]
For $m\geq2$, the matrix defining $Q(0,w)$ is irreducible because $H$ is connected (for example, see \cite{Varga}, Theorem~1.6). This matrix is diagonally dominant, with nonnegative diagonal entries and nonpositive off-diagonal entries.

By Taussky's theorem \cite[Theorem~III]{Taussky1949}, we have $Q(0,w)=0$ if and only if $\omega_i(w)=d_i$ for every $i$.
For $m=1$, the same equivalence follows directly.

Since every term $1-\cos(s_{i,j}\theta)$ is nonnegative, the identity $\omega_i(w)=d_i$ is equivalent to
$s_{i,j}\theta\in2\pi\mathbb{Z}$ for every jump.
 The greatest common divisor condition guarantees that B\'ezout's identity
$\sum_{i,j}c_{i,j}s_{i,j}=1$ holds for some integers $c_{i,j}.$ 
As a results, we obtain
$\theta=\theta(\sum_{i,j}c_{i,j}s_{i,j})=\sum_{i,j}c_{i,j}(s_{i,j}\theta)\in 2\pi\mathbb{Z}.$
Hence $\theta=0$ and $w=1$.

Since every  zero of $R(w)$ is a zero of $Q(0,w)$, the conclusion follows.
\end{proof}

The main result of this  section is the following theorem.

\smallskip

\begin{theorem}
\label{thm:asymptotic_general}
Suppose that the base graph $H$ and all jumps $s_{i,j}$ are fixed, that
\[
\gcd(s_{i,j}:1\leq i\leq m,\ 1\leq j\leq k_i)=1,
\]
and that the assumptions of Theorem \ref{thm:kirchhoff_exact} hold. Then the following asymptotic formula holds:
\[
\begin{aligned}
\operatorname{Kf}(H_n)
&=n^3\left(\frac{m}{6R'(1)}\right)
+n^2\left(-\frac{m}{R(\infty)}+\sum_{\substack{S(z)=0\\ |z|>1}}\frac{m}{zS'(z)}\right)\\
&+n\left(\operatorname{Kf}(H)-\frac{m}{6R'(1)}-\frac{mR''(1)}{2(R'(1))^2}\right)+O\left(\frac{n^2}{A^n}\right)
\qquad\text{as }n\to\infty.
\end{aligned}
\]
Here
\[
S(z)=R\left(\frac{z+z^{-1}}{2}\right)
\]
and
\[
A=\min\{|z|:S(z)=0,\ |z|>1\}
\]
when this set is nonempty. Otherwise, the sum over roots of $S(z)$ is empty and the
remainder vanishes.  In the latter case, \(\operatorname{Kf}(H_n)\) is a cubic polynomial in \(n\) with zero constant term.
\end{theorem}

\begin{proof} Let $S(z) = R\left(\frac{z + z^{-1}}{ 2}\right).$ To  prove the  stated result, we have to rewrite the main statement of  Theorem~\ref{thm:kirchhoff_exact} in the following form
\[\begin{aligned}
\frac{\operatorname{Kf}(H_n)}{mn}
=\frac{\operatorname{Kf}(H)}{m}
-\frac{n}{R(\infty)}+\frac{1}{2R'(1)}
\left(\frac{n^2-1}{3}-\frac{R''(1)}{R'(1)}\right)+ 
\sum_{\substack{S(z)=0 \\ |z|>1}} 
\frac{n}{z S'(z)} \frac{z^n + 1}{z^n - 1}.
\end{aligned}\]

The latter follows from the above mentioned theorem  via the change of variables
\(w=\frac{z+z^{-1}}{2}\). Indeed, using  the identities  $T_n\left(\frac{z + z^{-1}}{2}\right) = \frac{z^n + z^{-n}}{2}$ and $U_{n-1}\left(\frac{z + z^{-1}}{2}\right) = \frac{z^n - z^{-n}}{z - z^{-1}}$, we have
\[
\frac{n U_{n-1}(w)}{R'(w)(T_n(w) - 1)} = \frac{n}{z S'(z)} \frac{z^n+1}{z^n-1}.
\]
By Lemma~\ref{lem:no_more_zero}, $w=1$ is the only zero of $R(w)$ in $[-1,1]$.

Each other zero $\alpha$ of $R(w)$ corresponds to two reciprocal zeros of $S(z)$, since
\[
z^2-2\alpha z+1=0.
\]
Neither is on the unit circle, because $|z|=1$
implies
\[
\frac{z+z^{-1}}{2}\in[-1,1].
\]
Hence exactly one of these zeros satisfies $|z|>1$.
Since $R'(\alpha)\neq0$ and $z\neq\pm1$, we also have $S'(z)\neq0$.
This yields the equality
\[
\begin{aligned}
\sum_{\substack{\alpha\neq1\\R(\alpha)=0}}\frac{nU_{n-1}(\alpha)}{R'(\alpha)(T_n(\alpha)-1)}
&=\sum_{\substack{S(z)=0\\|z|>1}}\frac{n}{zS'(z)}\frac{z^n+1}{z^n-1}.
\end{aligned}
\]

To determine the asymptotic behavior of the final term in the derived formula, suppose first that the set of zeros of $S(z)$ outside the unit circle is nonempty. We introduce the constant
\[
A=\min\{|z|:S(z)=0,\ |z|>1\}.
\]
Since $S(z)$ is a rational function, this set is finite, and consequently $A>1$. As $n\to\infty$, we have
\[
\begin{aligned}
\sum_{\substack{S(z)=0\\|z|>1}}\frac{n}{zS'(z)}\frac{z^n+1}{z^n-1}
&=\sum_{\substack{S(z)=0\\|z|>1}}\frac{n}{zS'(z)}\left(1+O(|z|^{-n})\right)\\
&=\sum_{\substack{S(z)=0\\|z|>1}}\frac{n}{zS'(z)}+O\left(\frac{n}{A^n}\right).
\end{aligned}
\]
If the set is empty, the corresponding sum and the remainder are identically zero.

Substituting this expression into the rewritten form of Theorem \ref{thm:kirchhoff_exact}, 
multiplying by $mn$, and collecting terms gives the desired asymptotic formula.
\end{proof}
 
We now apply Theorem~\ref{thm:asymptotic_general} to circulant graphs, which can be viewed as foliations over a one-vertex base graph. A similar result was previously established in \cite{MednykhMednykh2020Dokl}.
\medskip

\begin{corollary}
\label{cor:asymptotic_circulant}
Let $G_n=C_n(s_1,s_2,\dots,s_k)$ be a circulant graph with fixed jumps satisfying
\[
\gcd(s_1,s_2,\dots,s_k)=1.
\]

Suppose that every zero of the Laurent polynomial  $L(z)=2k-\sum_{j=1}^{k}(z^{s_j}+z^{-s_j})$ other than $z = 1$ is simple.
Then the following asymptotic formula holds:
\[
\begin{aligned}
\operatorname{Kf}(G_n)
&=\frac{n}{12\sum_{j=1}^{k}s_j^2}\left(n^2-\frac{\sum_{j=1}^{k}s_j^4}{\sum_{j=1}^{k}s_j^2}\right)
-\sum_{\substack{L(z)=0\\ |z|>1}}\frac{n^2}{zL'(z)}+O\left(\frac{n^2}{A^n}\right) \qquad\text{as }n\to\infty,
\end{aligned}
\]
where $A=\min\{|z|:L(z)=0,\ |z|>1\}$
when this set is nonempty.
Otherwise, the sum is empty and the remainder vanishes identically. This occurs only when $G_n$ is a circle on $n$ vertices and $L(z)=2-z-z^{-1}.$
\end{corollary}


\begin{proof}Since  $G_n$ is a circulant foliation over the one-vertex graph $H$, we have $m=1$ and $\operatorname{Kf}(H)=0$.
In this case, $R(w)=2\sum_{j=1}^{k}(T_{s_j}(w)-1)$ and  $L(z)=-R((z+z^{-1})/2)$. 
The derivative of $(z+z^{-1})/2$ vanishes only at $z=\pm1$, and  Lemma  \ref{lem:no_more_zero} excludes  $w=-1$ as a zero of $R$. All other zeros therefore retain their multiplicities under the change of variables. 
Also,
$
R(\infty)=\infty,\ \
R'(1)=2\sum_{j=1}^{k}s_j^2,\ \
R''(1)=\frac{2}{3}\sum_{j=1}^{k}s_j^2(s_j^2-1).
$

Substitution into Theorem \ref{thm:asymptotic_general} gives the stated formula.
\end{proof}
\smallskip

One more corollary of Theorem~\ref{thm:asymptotic_general} describes a family of graphs $H_n$ 
whose Kirchhoff index $\operatorname{Kf}(H_n)$ is a cubic polynomial in $n$ without a constant term.
These graphs are known as \emph{rotation graphs.}
\medskip

\begin{corollary}
\label{cor:cubic polynomial} 
Let $H$ be a connected graph on $m$ vertices $v_1,\ldots,v_m$. 
For $n\ge3$, let $G_a=C_n(1)$ for some $1\le a\le m$ and $G_i=C_n(\emptyset)$ for $i\ne a$. 
Let $r_{ij}$ denote the effective resistance between $v_i$ and $v_j$ in the graph $H.$
Put $\rho_a=\sum_{j=1}^m r_{aj}.$ Then the circulant foliation $H_n=H_n(G_1,\ldots,G_m)$ satisfies
$${\rm Kf}(H_n)=\frac{m^2}{12}(n^3-n)+mn(n-1)\rho_a+n\,{\rm Kf}(H).$$
\end{corollary}

Proof. In this case $\mathcal E=\{1,\ldots,m\}\setminus\{a\}$, so the matrix $B$ of Remark~2 is precisely $B_a$.
As $(B_a^{-1})_{jj}=r_{aj}(H)$ for $j\ne a$, we have ${\rm tr}(B_a^{-1})=\rho_a$. For $m=1$ we take $\rho_a=0$ and the trace over the empty index set to be zero.

Only the diagonal entry at $v_a$ changes. Expanding in this entry gives
\[
Q(\lambda,w)=\chi_H(\lambda)+(2-2w)\det(B_a-\lambda I),
\qquad \chi_H(\lambda)=\det(L(H)-\lambda I).
\]
By Lemma~5.1, $\chi_H'(0)=-m\tau,$ where $\tau$ is the number of spanning trees in graph $H$. Jacobi's formula gives
\[
\left.\frac{d}{d\lambda}\det(B_a-\lambda I)\right|_{\lambda=0}
=-\det(B_a){\rm tr}(B_a^{-1})=-\tau\rho_a.
\]
Consequently,
\[
\partial_\lambda Q(0,w)=-\tau\bigl(m+(2-2w)\rho_a\bigr),
\qquad R(w)=\frac{2(w-1)}{m-2\rho_a(w-1)}.
\]
It follows that
\[
R'(1)=\frac2m,\quad R''(1)=\frac{8\rho_a}{m^2},\quad
\frac{R''(1)}{R'(1)}=\frac{4\rho_a}{m},\quad
\frac1{R(\infty)}=-\rho_a.
\]
The graph $H_n$ is connected and $w=1$ is the only zero of $R$. This implies that the sum over the other zeros in Theorem~5.2 is empty. Thus
\[
\begin{aligned}
\frac{{\rm Kf}(H_n)}{mn}
&=\frac{{\rm Kf}(H)}{m}+n\rho_a+
  \frac m4\left(\frac{n^2-1}{3}-\frac{4\rho_a}{m}\right)\\
&=\frac{{\rm Kf}(H)}{m}+(n-1)\rho_a+\frac{m(n^2-1)}{12}.
\end{aligned}
\]
Multiplying by $mn$ gives the result. \qed
\bigskip

\section{Examples}
\label{sec:examples}

\subsection{Circulant graph
\texorpdfstring{$C_n(s_1,s_2,\dots,s_k)$}{Cn(s1,...,sk)}}
We consider the classical circulant graph $G_n=C_n(s_1,s_2,\dots,s_k)$ as a foliation $H_n(G_1)$ on the one-vertex graph $H=\{v_1\}$ with the fiber $G_1=C_n(s_1,s_2,\dots,s_k)$. In this case,
\[
Q(\lambda,w)=2k-\lambda-\sum_{p=1}^{k}2T_{s_p}(w)
\]
and $R(w)=-Q(0,w)$. Then $R(\infty)=\infty$, $n/R(\infty)=0$,
\[
R'(1)=2\sum_{i=1}^{k}s_i^2
\]
and
\[
R''(1)=\frac23\sum_{i=1}^{k}s_i^2(s_i^2-1).
\]
Under the assumptions of Theorem \ref{thm:kirchhoff_exact}, we recover the formula obtained earlier in \cite{MednykhMednykh2020Dokl,MednykhMednykh2024Sib}; see also \cite[Theorem~4.5]{MednykhMednykh2023}:
\[
\begin{aligned}
\operatorname{Kf}(G_n)
=\frac{n}{12\sum_{j=1}^{k}s_j^2}\left(n^2-\frac{\sum_{j=1}^{k}s_j^4}{\sum_{j=1}^{k}s_j^2}\right)
+\sum_{\substack{\alpha\neq1\\R(\alpha)=0}}\frac{1}{R'(\alpha)}\frac{n^2U_{n-1}(\alpha)}{T_n(\alpha)-1}.
\end{aligned}
\]

\subsection{I-graph \texorpdfstring{$I(n;k,l)$}{I(n;k,l)} and the generalized Petersen graph \texorpdfstring{$GP(n,k)$}{GP(n,k)}}

Let $H$ be a path graph on two vertices, $G_1=C_n(k)$ and $G_2=C_n(l)$.
Then $I(n;k,l)=H_n(G_1,G_2)$ and $GP(n,k)\cong I(n;k,1)$. We get
\[
\begin{aligned}
P(\lambda,z)
=(3-\lambda-z^k-z^{-k})(3-\lambda-z^l-z^{-l})-1
\end{aligned}
\]
and
\[
Q(\lambda,w)
=(3-\lambda-2T_k(w))(3-\lambda-2T_l(w))-1.
\]

We now consider two cases for which the Kirchhoff index has a simple explicit form.

Note that $\operatorname{Kf}(H)=1.$

\medskip

\noindent
\textbf{Graph $I(n;1,1)$ ($n$-prism graph).}
We have
\[
Q(\lambda,w)=(3-\lambda-2w)^2-1
\]
and
\[
R(w)=\frac{2(w-1)(w-2)}{2w-3}.
\]
Then $R(\infty)=\infty$, $R'(1)=2$, and $R''(1)=4$. The equation $R(w)=0$ has two solutions $w=1$ and $w=2$, with $R'(2)=2$. Hence, by Theorem \ref{thm:kirchhoff_exact},
\[
\frac{1}{2n}\operatorname{Kf}(I(n;1,1))
=\frac{n^2-1}{12}+\frac{nU_{n-1}(2)}{2(T_n(2)-1)}.
\]
By Theorem \ref{thm:asymptotic_general},
\[
\frac{1}{2n}\operatorname{Kf}(I(n;1,1))
=\frac{n^2-1}{12}+\frac{n}{2\sqrt3}+O\left(\frac{n}{A^n}\right),
\]
where $A=2+\sqrt3$.

\medskip

\noindent
\textbf{Graph $I(n;0,1)$ (sunlet graph).}
This graph is obtained by attaching a pendant vertex to each vertex of the cycle $C_n$. Here
\[
Q(\lambda,w)
=2-2w-4\lambda+2w\lambda+\lambda^2
\]
and
\[
R(w)=-\frac{w-1}{w-2}.
\]
Then $R(\infty)=-1$, $R'(1)=1$, and $R''(1)=2$. The equation $R(w)=0$ has a unique solution $w=1$. So, by Theorem \ref{thm:kirchhoff_exact},
\[
\operatorname{Kf}(I(n;0,1))=\frac n3(n^2+6n-4).
\]
In this case, the Kirchhoff index is exactly a cubic polynomial in $n$.

\subsection{Generalized Y-graph}

Consider the generalized Y-graph $Y_n(G_1,G_2,G_3)$, where $G_i=C_n(s_{i,1},s_{i,2},\dots,s_{i,k_i})$, $i=1,2,3$. In the particular case $G_1=G_2=G_3=C_n(1)$, we have the Y-graph $Y_n(1,1,1)$. Here the number of vertices of the base graph $Y$ is $m=4$, and the reduced Kirchhoff index of $Y$ is
\[
\frac1m\operatorname{Kf}(Y)=\frac94.
\]

Also,
\[
Q(\lambda,w)=(-3+2w+\lambda)^2(6-6w-6\lambda+2w\lambda+\lambda^2)
\]
and
\[
R(w)=-\frac{3(w-1)(2w-3)}{2w^2-15w+15}.
\]
Then $R(\infty)=-3$, $R'(1)=3/2$, and $R''(1)=21/2$. The equation $R(w)=0$ has two solutions $w=1$ and $w=3/2$, with $R'(3/2)=1$.

As a result, by Theorem \ref{thm:kirchhoff_exact}, we obtain the exact formula
\[
\begin{aligned}
\operatorname{Kf}(Y_n(1,1,1))
=4n\left(\frac94+\frac n3+\frac{n^2-22}{9}+\frac{nU_{n-1}(3/2)}{T_n(3/2)-1}\right).
\end{aligned}
\]
By Theorem \ref{thm:asymptotic_general}, we have the following asymptotic behavior:
\[
\begin{aligned}
\operatorname{Kf}(Y_n(1,1,1))
=4n\left(\frac94+\frac n3+\frac{n^2-22}{9}+\frac{2n}{\sqrt5}\right)+O\left(\frac{n^2}{A^n}\right),
\end{aligned}
\]
where $A=(3+\sqrt5)/2$.

\subsection{Generalized H-graph}

Consider the generalized H-graph $H_n(G_1,G_2,G_3,G_4)$. In the case $G_1=G_2=G_3=G_4=C_n(1)$, we have the H-graph $H_n(1,1,1,1)$.
The base graph $H$ has $m=6$ vertices and
\[
\frac1m\operatorname{Kf}(H)=\frac{29}{6}.
\]

A direct computation gives
\[
R(w)=-\frac{4(w-1)(2w-3)(4w-5)}{24w^3-164w^2+294w-157}.
\]
Then $R(\infty)=-4/3$, $R'(1)=4/3$, and $R''(1)=160/9$. The equation $R(w)=0$ has three solutions $w=1$, $w=5/4$, and $w=3/2$, with $R'(5/4)=16/9$ and $R'(3/2)=1$.

By Theorem~\ref{thm:kirchhoff_exact}, we obtain
\[
\begin{aligned}
\frac{\operatorname{Kf}(H_n(1,1,1,1))}{6n}
={}&\frac{29}{6}+\frac{3n}{4}
+\frac{n^2-41}{8}
+\frac{9nU_{n-1}(5/4)}
{16(T_n(5/4)-1)}+\frac{nU_{n-1}(3/2)}
{T_n(3/2)-1}.
\end{aligned}
\]

The corresponding zeros of $S(z)$ outside the unit circle are $2$ and $(3+\sqrt5)/2$.
By Theorem~\ref{thm:asymptotic_general}, we obtain
\[
\begin{aligned}
\operatorname{Kf}(H_n(1,1,1,1))
={}&\frac34n^3
+\left(9+\frac{12}{\sqrt5}\right)n^2
-\frac74n
+O\left(\frac{n^2}{2^n}\right).
\end{aligned}
\]

\section*{Acknowledgments}

The work of the first and second authors was carried out within the framework of the state contract of the Sobolev Institute of Mathematics (project no. FWNF-2026-0026).
The third author received no external funding for this work.

\end{document}